\documentclass[11pt,reqno]{amsart}
\usepackage[T1]{fontenc}
\usepackage{lmodern,amsmath,amssymb,mathtools,microtype}
\usepackage[hidelinks]{hyperref}
\hypersetup{pdftitle={A separable Banach space with a nonplastic unit ball},
  pdfauthor={Matthew J. Colbrook and Siavash Sadeghi}}
\numberwithin{equation}{section}
\newtheorem{theorem}{Theorem}[section]
\newtheorem{corollary}[theorem]{Corollary}
\newtheorem{lemma}[theorem]{Lemma}
\newtheorem{proposition}[theorem]{Proposition}
\newcommand{\N}{\mathbb N}
\newcommand{\Z}{\mathbb Z}

\newcommand{\norm}[1]{\lVert #1\rVert}
\DeclareMathOperator{\dist}{dist}
\DeclareMathOperator{\supp}{supp}
\DeclareMathOperator{\Lip}{Lip}
\newcommand{\articledoi}[2]{\href{https://doi.org/#1}{\emph{#2}}}
\newcommand{\arxivref}[1]{\href{https://arxiv.org/abs/#1}{arXiv:#1}}
\title[A nonplastic unit ball]{A separable Banach space\\with a nonplastic unit ball}
\author{Matthew J. Colbrook}
\address[Matthew J. Colbrook]{Centre for Mathematical Sciences,
University of Cambridge, Wilberforce Road, Cambridge CB3 0WA, United Kingdom}
\email{m.colbrook@damtp.cam.ac.uk}
\author{Siavash Sadeghi}
\address[Siavash Sadeghi]{Department of Mathematics and Statistics, Mathematics Building,
University of Reading, Whiteknights Campus, Reading RG6 6AX, United Kingdom}
\email{s.sadeghi@pgr.reading.ac.uk}
\date{}
\begin{document}
\begin{abstract}
We give a human digestion of an AI-generated proof that a separable real Banach space can have a nonplastic unit ball. A midpoint argument rules out a nonexpansive bijection from the closed unit ball of real $c_0$ onto that of real $\ell_1$. In the opposite direction we construct a nonexpansive bijection $F$ that fixes zero. The inverse image of every nonempty relatively open set contains infinitely many unit vectors at pairwise distance two. The image of an exposed face contains a dense $G_\delta$ subset of the ball of $c_0$. To prove surjectivity we map closed subsets of this face bijectively and nonexpansively onto successive Borel subsets of the target. A bilateral shift then gives a separable real Banach space whose closed unit ball admits a nonexpansive bijection onto itself with nowhere continuous inverse. This answers the question of Cascales, Kadets, Orihuela and Wingler on the plasticity of unit balls.
\end{abstract}
\maketitle

\section{Introduction}

The first coordinate vector $e_1$ and its negative have a unique metric midpoint in the closed unit ball of real $\ell_1$. Indeed, for every $z\in\ell_1$,
\[
        \max\{\norm{z-e_1}_1,\norm{z+e_1}_1\}=1+\norm{z}_1,
\]
so zero is the only point within distance one of both $e_1$ and $-e_1$. Now let $u,v$ belong to the closed unit ball of $c_0$ and let $m=(u+v)/2$. Choose $j$ such that $|u_j|,|v_j|<1/4$. Both $m$ and $m+e_j/2$ belong to the ball and are within distance one of $u$ and $v$ in the supremum norm. A nonexpansive ($1$-Lipschitz) map taking $u$ to $e_1$ and $v$ to $-e_1$ must therefore send both $m$ and $m+e_j/2$ to zero. In particular, the image of a nonexpansive injection from the ball of $c_0$ into that of $\ell_1$ cannot contain both $e_1$ and $-e_1$.

In the opposite direction a nonexpansive bijection exists. Throughout, $B_E$ and $S_E$ denote the closed unit ball and unit sphere of a real Banach space $E$. The nonnegative sequences of sum one form the face $P$ of $B_{\ell_1}$ exposed by the functional $x\mapsto\sum_{k\ge1}x_k$.

\begin{theorem}\label{th:pair}
There is a nonexpansive bijection $F:B_{\ell_1}\to B_{c_0}$ that fixes zero and has the following properties.
\begin{enumerate}
\item\label{item:collapse} For every nonempty relatively open set $O\subseteq B_{c_0}$, $F^{-1}(O)$ contains infinitely many points of $P$ at pairwise distance two.
\item\label{item:face} $F(P)$ contains a dense $G_\delta$ subset of $B_{c_0}$.
\end{enumerate}
\end{theorem}

At each step of the construction we define a nonexpansive injection on an open subset of $B_{\ell_1}$. Its odd coordinates distinguish points of that subset, and its even coordinates place the image in a specified Borel set $T\subseteq B_{c_0}$ (Section~\ref{sec:extension}). The image is Borel by the Lusin--Souslin theorem, so its complement in $T$ is also Borel. To cover this complement at the next step, we use points of $P$ indexed by branches of a tree, with mass $2^{-r}$ at the vertex of depth $r$ along each branch. Lemma~\ref{lem:borel} gives a single nonexpansive map on a closed set of these points. For every Borel set $E\subseteq B_{c_0}$, this map restricts to a bijection from a suitable closed subset onto $E$.

Zavarzina proved that every nonexpansive bijection $B_E\to B_{\ell_1}$ is an isometry \cite[Theorem~3.5]{Zav}. She asked whether the conclusion holds for every target space and whether the existence of such a bijection implies that the spaces are isometric. Theorem~\ref{th:pair} answers both questions in the negative. By part~\textup{(\ref{item:collapse})}, the inverse image of every neighbourhood in $B_{c_0}$ has diameter two, so $F^{-1}$ is nowhere continuous. An isometry of $c_0$ onto $\ell_1$ could be translated to fix zero and would then restrict to an isometry of $B_{c_0}$ onto $B_{\ell_1}$, contrary to the midpoint argument. Since $c_0^*=\ell_1$ is separable and $\ell_1^*=\ell_\infty$ is nonseparable, $c_0$ and $\ell_1$ are not linearly isomorphic.

Kurik proved that a nonexpansive bijection $B_E\to B_G$ which maps $S_E$ into $S_G$ extends to a surjective linear isometry \cite[Theorem~1]{Sphere}. By part~\textup{(\ref{item:face})} of Theorem~\ref{th:pair}, $F^{-1}$ maps a dense $G_\delta$ subset of the open unit ball of $c_0$ into the face $P\subset S_{\ell_1}$.

\subsection*{Plasticity of the unit ball}
A metric space is \emph{expand-contract plastic}, or simply \emph{plastic}, if every nonexpansive bijection of the space onto itself is an isometry \cite{NPW}. Freudenthal and Hurewicz proved this for totally bounded spaces \cite[Satz~Ib]{FH}. In particular, the unit ball of every finite-dimensional normed space is plastic. Cascales, Kadets, Orihuela and Wingler proved the same for strictly convex Banach spaces and asked whether the unit ball of every Banach space is plastic \cite[\S2, Theorem~2.6]{CKOW}.

Both unit balls in Theorem~\ref{th:pair} are plastic. Kadets and Zavarzina established this for $B_{\ell_1}$ \cite[Theorem~1]{KZellone}. They later proved that every nonexpansive bijection $B_E\to B_G$ is an isometry when $G$ is an $\ell_1$-sum of strictly convex spaces \cite[Theorem~3.1]{KZ}. Leo proved that a nonexpansive bijection of $B_{c_0}$ onto itself is an isometry if its inverse is continuous \cite[Theorem~3.1]{Leo}. Tang removed the continuity hypothesis \cite[Theorem~3.5]{Tang}.

Cascales, Kadets, Orihuela and Wingler used a bilateral shift to construct a nonplastic ellipsoid with the ambient Hilbert space norm \cite[Example~2.7]{CKOW}. Kurik showed that if a nonexpansive bijection $B_E\to B_G$ fails to be an isometry, then a suitable $\ell_\infty$-sum of copies of $E$ and $G$ has a nonplastic unit ball \cite[proof of Theorem~3.1]{Kurik}. For $E=\ell_1$ and $G=c_0$ the same shift acts on the $c_0$-sum, giving a separable example. Here $\N=\{1,2,\ldots\}$ and $c_0(\N,E)$ denotes the space of sequences in $E$ converging to zero, equipped with the supremum norm. The symbol $\oplus_\infty$ denotes the direct sum with the maximum norm.

\begin{corollary}\label{cor:self}
The separable Banach space $Z=c_0(\N,\ell_1)\oplus_\infty c_0$ admits a nonexpansive bijection $H:B_Z\to B_Z$ fixing zero. There is an exposed face $P_Z$ of $B_Z$ such that $H(P_Z)$ contains a dense $G_\delta$ subset of $B_Z$. For every nonempty relatively open set $O\subseteq B_Z$, $H^{-1}(O)$ contains infinitely many points of $P_Z$ at pairwise distance two.
\end{corollary}

In particular, $H^{-1}$ is nowhere continuous. This answers Fakhoury's question whether every nonexpansive bijection of the unit ball of a Banach space onto itself is a homeomorphism \cite[Introduction, after Corollary~1.4]{Fakhoury}.

\section{A representation of Borel sets on an exposed face}\label{sec:paths}

Choose a countable dense subset $Q$ of $Y=B_{c_0}$ consisting of finitely supported sequences. For each $n\ge1$, take a separate copy of the rooted tree of finite sequences in $Q\times\N$, ordered by extension. The root is the empty sequence. Let $V_n$ consist of the remaining vertices in the $n$th tree and let $V$ be the disjoint union of the $V_n$. Since $V$ is countably infinite, we may identify $B_{\ell_1}$ with $X=B_{\ell_1(V)}$ by reindexing the coordinates. Under this identification $P$ consists of the nonnegative vectors of norm one. For $s\in V$, let $e_s$ denote the corresponding unit vector.

An infinite branch $\omega$ in the $n$th tree determines a vector
\[
                  a(\omega)=\sum_{r=1}^{\infty}2^{-r}e_{\omega|r}.
\]
Here $\omega|r\in V_n$ is the initial segment of $\omega$ of length $r$. The coefficients sum to one, so $a(\omega)\in P$. Suppose that two distinct branches $\omega,\omega'$ have a longest common initial segment of length $r$, with $r=0$ if they belong to different trees. Beyond level $r$ the two tails have disjoint supports and each has $\ell_1$-norm $2^{-r}$. Hence $\norm{a(\omega)-a(\omega')}_1=2^{1-r}$.

Let $q_r(\omega)\in Q$ be the first coordinate of the $r$th pair in $\omega$, and let $\epsilon_r=2^{-r-3}$. Define $C_n$ to be the set of vectors $a(\omega)$ for branches $\omega$ of the $n$th tree satisfying
\begin{equation}\label{eq:admissible}
        \norm{q_r(\omega)-q_s(\omega)}_\infty
                        \le \epsilon_r+\epsilon_s\qquad(r,s\ge1).
\end{equation}
Let $C=\bigcup_{n\ge1}C_n$. A Cauchy sequence in $C$ eventually belongs to one $C_n$. By the distance formula, for each $r$ the initial segments of length $r$ are eventually constant. They determine a branch $\omega$ satisfying \eqref{eq:admissible}, and the sequence converges to $a(\omega)$. Thus $C$ and each $C_n$ are closed in $X$.

Since $Y$ is complete, \eqref{eq:admissible} defines a map $g:C\to Y$ by $g(a(\omega))=\lim_r q_r(\omega)$, with
\begin{equation}\label{eq:radius}
                    \norm{g(a(\omega))-q_r(\omega)}_\infty\le\epsilon_r.
\end{equation}
If the longest common initial segment of two distinct branches has length $r\ge1$, their images under $g$ are within $2\epsilon_r<2^{1-r}$ of each other. For $r=0$, the distance between the two vectors equals the diameter of $Y$. Hence $g$ is nonexpansive.

\begin{lemma}\label{lem:borel}
Given a Borel set $E\subseteq Y$ and $n\ge1$, there exists a closed subset $A\subseteq C_n$ such that $g|_A$ is a bijection onto $E$.
\end{lemma}

\begin{proof}
By the Borel representation theorem, $E$ is the image of a closed subset $L$ of the Baire space $\N^\N$ under a continuous bijection $\varphi:L\to E$ \cite[Theorem~13.7]{Kechris}. For $E=\varnothing$ take $A=\varnothing$.

For each $r$ there is a locally constant function $p_r:L\to Q$ such that $\norm{p_r(u)-\varphi(u)}_\infty<\epsilon_r$ for every $u\in L$. Indeed, the sets of sequences in $L$ with a given initial segment form a basis for its topology. By continuity, each $u\in L$ has a shortest initial segment for which the corresponding set has image in an open $\epsilon_r$-ball with centre in $Q$. Two of the resulting sets that meet are nested, and proper inclusion would contradict the choice of a shortest initial segment. They therefore partition $L$. On each member of the partition take the centre of one such ball as the value of $p_r$.

For $u\in L$, let $\omega(u)$ be the branch in the $n$th tree with successive pairs $(p_r(u),u_r)$. The estimate for $p_r$ gives \eqref{eq:admissible} and $g(a(\omega(u)))=\varphi(u)$. Hence $g$ maps $A=\{a(\omega(u)):u\in L\}$ bijectively onto $E$. To see that $A$ is closed, suppose $a(\omega(u^i))$ converges in $X$. For each $r$ the vertices $\omega(u^i)|r$ are eventually constant. In particular, $u^i$ converges coordinatewise to some $u\in L$, since $L$ is closed in $\N^\N$. Local constancy gives $p_r(u^i)=p_r(u)$ for all sufficiently large $i$. Thus the initial segments of length $r$ eventually agree with $\omega(u)|r$ for every $r$, and the limit in $X$ is $a(\omega(u))$.
\end{proof}

We next consider extensions of $g|_A$. For maps into $c_0$, even extension to one more point can increase the Lipschitz constant. For example, $e_j/2\mapsto e_j$ is nonexpansive from a subset of $B_{\ell_1}$ into $B_{c_0}$. A nonexpansive extension to zero would have to take a value with every coordinate at least $1/2$. Lancien and Randrianantoanina proved that the same failure of extension can occur in every infinite-dimensional Banach space \cite[proof of Theorem~2.1]{LR}.

At a point $x\notin A$, the $j$th coordinate $t$ of a nonexpansive extension must satisfy $|t-g_j(a)|\le\norm{x-a}_1$ for every $a\in A$, where $g_j(a)$ is the $j$th coordinate of $g(a)$. When $A=C$ and $x=0$, these inequalities force $t=0$, since every point of $C$ has norm one and $g(C)$ contains both $e_j$ and $-e_j$ by Lemma~\ref{lem:borel}. For $x\ne0$, the inequalities admit a common interval about zero for all sufficiently large $j$.

\begin{lemma}\label{lem:tail}
Let $A$ be a nonempty closed subset of $C$ and let $x\in X\setminus(A\cup\{0\})$. There are $\eta>0$ and $J\in\N$ such that
\begin{equation}\label{eq:margin}
       |g_j(a)|+\eta\le\norm{x-a}_1\qquad (a\in A,\ j\ge J).
\end{equation}
\end{lemma}

\begin{proof}
If \eqref{eq:margin} fails, there are $j_i\to\infty$ and $a_i=a(\omega_i)\in A$ with $|g_{j_i}(a_i)|>\norm{x-a_i}_1-1/i$. After passage to a subsequence, either $a_i$ converges in $A$, or for some $r\ge0$ the first $r$ vertices are common to all the branches $\omega_i$ and their vertices at level $r+1$ are pairwise distinct. To see this, consider the vertices at level one in the disjoint union of the trees. If one occurs infinitely often, restrict to the corresponding subsequence and repeat at the next level. If this is possible at every level, a diagonal subsequence converges by the distance formula and closedness of $A$. Otherwise, at the first level where each vertex occurs only finitely often, select a subsequence with distinct vertices.

In the first case let $a=\lim_i a_i$. Norm convergence of $g(a_i)$ to $g(a)\in c_0$ gives $g_{j_i}(a_i)\to0$, whereas $\norm{x-a_i}_1\to\norm{x-a}_1>0$. In the second case, let $v$ be the sum over the common initial segment, with $v=0$ for $r=0$. The vectors $u_i=a_i-v$ have disjoint supports and norm $2^{-r}$. The coordinatewise triangle inequality gives
\[
  0\le \norm{x-v}_1+2^{-r}-\norm{x-a_i}_1
      \le 2\sum_{s\in\supp u_i}|x_s-v_s|.
\]
The right-hand side tends to zero since $x-v\in\ell_1(V)$ and the supports are disjoint. Thus $\norm{x-a_i}_1\to\norm{x-v}_1+2^{-r}$. If $r\ge1$, the common vertex at level $r$ determines the same $q_r\in Q$ for all the branches. This vector has finite support, so \eqref{eq:radius} gives $\limsup_i |g_{j_i}(a_i)|\le\epsilon_r<2^{-r}$. If $r=0$, then $\norm{x-a_i}_1\to1+\norm{x}_1>1$, whereas $|g_{j_i}(a_i)|\le1$. In each case we obtain a contradiction.
\end{proof}

\section{Nonexpansive extensions with prescribed tails}\label{sec:extension}

Let $\varnothing\ne W\subseteq X$ and let $h:W\to Y$ be nonexpansive. At $x\in X$, the possible values of a real-valued $1$-Lipschitz extension of $h_j$ form the interval
\begin{equation}\label{eq:interval}
 I_j(h,x)=\left[
 \sup_{u\in W}\bigl(h_j(u)-\norm{x-u}_1\bigr),\
 \inf_{u\in W}\bigl(h_j(u)+\norm{x-u}_1\bigr)\right].
\end{equation}
The endpoints, as functions of $x$, are the least and greatest $1$-Lipschitz extensions of $h_j$ (McShane \cite[Theorem~1]{McShane} and Whitney \cite[p.~63, footnote]{Whitney}). In particular, $I_j(h,x)=\{h_j(x)\}$ on $W$. For $h=g|_A$, the estimate in Lemma~\ref{lem:tail} is precisely the inclusion $[-\eta,\eta]\subseteq I_j(h,x)$ for $j\ge J$.

Suppose $m_j:X\to[-1,1]$ is $1$-Lipschitz. Projecting $m_j(x)$ onto $I_j(h,x)$ gives a $1$-Lipschitz extension of $h_j$. Indeed, the projection is the median of three $1$-Lipschitz functions, and pointwise minima and maxima preserve the Lipschitz bound. The interval meets $[-1,1]$ since its left endpoint is at most $1$ and its right endpoint is at least $-1$. Thus the projection takes values in $[-1,1]$ and equals $m_j(x)$ wherever $m_j(x)\in I_j(h,x)$.

For injectivity we shall prescribe a tail that determines both $n$ and $x$. Choose $\nu:\N\to V$ taking each value infinitely often. For $n\ge0$, let $t_n=n/(n+1)$ and define
\begin{equation}\label{eq:code}
        M_{n,2r}(x)=\frac{t_n}{4r},\qquad
        M_{n,2r-1}(x)=\frac{x_{\nu(r)}}{4r}\qquad(r\ge1).
\end{equation}
Each coordinate is $1$-Lipschitz and both terms in \eqref{eq:code} are bounded in absolute value by $1/(4r)$. Hence $M_n:X\to Y$ is nonexpansive. If $M_n(x)-M_k(x')$ has finite support, the even coordinates give $t_n=t_k$, hence $n=k$. For each $s\in V$, the equality of the odd coordinates at arbitrarily large $r$ with $\nu(r)=s$ gives $x_s=x'_s$. In particular, $x=x'$. Define
\begin{equation}\label{eq:classes}
       T_n=\{y\in Y:4r\,y_{2r}=t_n\ \text{for all sufficiently large }r\}
                          \qquad(n\ge0).
\end{equation}
The sets $T_n$ are pairwise disjoint. Each is a countable union of closed sets, one for each possible starting index in \eqref{eq:classes}, and hence is Borel.

For $x\in X$, let $x^{(n)}$ denote its restriction to $V_n$. Define
\[
 U_n=\{x\in X:2\norm{x^{(n)}}_1>\norm{x}_1\}\quad(n\ge1),\qquad
 D=X\setminus\bigcup_{n\ge1}U_n .
\]
The $U_n$ are pairwise disjoint relatively open subsets of $X$, with $C_n\subseteq U_n$ and $0\in D$. We extend $g$ to $C\cup D$ first, so that the extensions from different closed subsets $A\subseteq C_n$ can use the same values on $D$.

\begin{proposition}\label{prop:extension}
There is an injective nonexpansive map $b:D\to T_0$ fixing zero and satisfying
\begin{equation}\label{eq:compactbound}
                       |b_j(d)|\le |M_{0,j}(d)|
                              \qquad(d\in D,\ j\ge1).
\end{equation}
For each $n\ge1$ and each closed $A\subseteq C_n$, there is a nonexpansive map $f:D\cup U_n\to Y$ that agrees with $b$ on $D$ and with $g$ on $A$. For every $x\in U_n\setminus A$, the difference $f(x)-M_n(x)$ has finite support. In particular, $f$ maps $U_n\setminus A$ injectively into $T_n$.
\end{proposition}

\begin{proof}
Let $d\in D$ and $a\in C_n$. Since $a$ is supported on $V_n$ and $2\norm{d^{(n)}}_1\le\norm{d}_1$,
\begin{equation}\label{eq:sep}
 \norm{d-a}_1\ge 1-\norm{d^{(n)}}_1+
         \sum_{k\ne n}\norm{d^{(k)}}_1\ge 1.
\end{equation}
As $|g_j(a)|\le1$, it follows that $0\in I_j(g,d)$. Let $b_j(d)$ be the projection of $M_{0,j}(d)$ onto this interval. Since the interval contains zero, \eqref{eq:compactbound} holds. In particular, $b(d)\in Y$ for all $d\in D$ and $b(0)=0$. Each $b_j$ is $1$-Lipschitz, so $b$ is nonexpansive.

For $d\ne0$, Lemma~\ref{lem:tail} applied to $C$ gives $\eta>0$ such that $[-\eta,\eta]\subseteq I_j(g,d)$ for all sufficiently large $j$. As $M_{0,j}(d)\to0$, we have $b_j(d)=M_{0,j}(d)$ eventually. At $d=0$ equality holds for every $j$. Hence $b(D)\subseteq T_0$, and \eqref{eq:code} gives the injectivity of $b$.

Now fix $n\ge1$ and a closed $A\subseteq C_n$. Define $h$ on $D\cup A$ by $h|_D=b$ and $h|_A=g|_A$. For $d\in D$ and $a\in A$, the inclusion $b_j(d)\in I_j(g,d)$ gives $|b_j(d)-g_j(a)|\le\norm{d-a}_1$ for every $j$. Thus $h$ is nonexpansive. For $x\in D\cup U_n$, let $f_j(x)$ be the projection of $M_{n,j}(x)$ onto $I_j(h,x)$. These scalar extensions define a nonexpansive map $f$ into $B_{\ell_\infty}$ that agrees with $h$ on $D\cup A$.

Let $x\in U_n\setminus A$. Since $D$ is closed, $\delta=\dist(x,D)>0$. Equations \eqref{eq:code} and \eqref{eq:compactbound} give $\sup_{d\in D}|b_j(d)|\to0$, so $[-\delta/2,\delta/2]\subseteq I_j(b,x)$ for all sufficiently large $j$. If $A\ne\varnothing$, intersecting with $I_j(g|_A,x)$ still leaves a fixed neighbourhood of zero for all large $j$, by Lemma~\ref{lem:tail}. Thus $M_{n,j}(x)\in I_j(h,x)$ eventually, since $M_{n,j}(x)\to0$. For these $j$ the projection gives $f_j(x)=M_{n,j}(x)$, so $f(x)\in Y$. The even coordinates in \eqref{eq:code} give $f(x)\in T_n$, and the odd coordinates determine $x$.
\end{proof}

\section{The bijection and the bilateral shift}\label{sec:consequences}

\begin{proof}[Proof of Theorem~\ref{th:pair}]
We construct $F$ successively on $D,U_1,U_2,\ldots$. For any closed $A_n\subseteq C_n$, Proposition~\ref{prop:extension} gives an extension that maps $U_n\setminus A_n$ injectively into $T_n$. We shall choose $A_{n+1}$ so that $g(A_{n+1})$ is the complement of this image in $T_n$.

Let $F=b$ on $D$. Since $b(D)\subseteq T_0$, the range we require for $g|_{A_1}$ is
\[
              R_1=\left(Y\setminus\bigcup_{n\ge1}T_n\right)\setminus b(D).
\]
By the Lusin--Souslin theorem, a continuous injection from a Borel subset of a complete separable metric space into another complete separable metric space has Borel image \cite[Theorem~15.1 and Corollary~15.2]{Kechris}. Thus $b(D)$ is Borel in $Y$, as $D$ is closed in $X$, and $R_1$ is Borel as well. By Lemma~\ref{lem:borel}, there is a closed $A_1\subseteq C_1$ which $g$ maps bijectively onto $R_1$. Proposition~\ref{prop:extension} extends $b$ and $g|_{A_1}$ to a nonexpansive map $F$ on $D\cup U_1$.

Suppose that $F$ has been defined on $D\cup U_1\cup\cdots\cup U_n$. Its restriction to the open set $U_n\setminus A_n$ is continuous and injective, with image in $T_n$. A second application of the Lusin--Souslin theorem shows that
\begin{equation}\label{eq:remainder}
                   R_{n+1}=T_n\setminus F(U_n\setminus A_n)
\end{equation}
is Borel in $Y$. Choose a closed $A_{n+1}\subseteq C_{n+1}$ which $g$ maps bijectively onto $R_{n+1}$. Proposition~\ref{prop:extension} now defines $F$ on $U_{n+1}$, with $F|_{D\cup U_{n+1}}$ nonexpansive. This completes the induction.

The definition of $R_1$ and \eqref{eq:remainder} give the disjoint unions
\[
\begin{aligned}
 Y\setminus\bigcup_{n\ge1}T_n &= b(D)\sqcup g(A_1),\\
 T_n &= F(U_n\setminus A_n)\sqcup g(A_{n+1}) \qquad(n\ge1).
\end{aligned}
\]
The sets on the left partition $Y$. The sets $D$, $A_n$ and $U_n\setminus A_n$ $(n\ge1)$ partition $X$. Since $F$ is injective on each of them, the displayed identities prove bijectivity.

To prove that $F$ is nonexpansive, it remains to consider $x\in U_n$ and $x'\in U_k$ with $n\ne k$. The segment $[x,x']\subseteq X$ meets $D$, since otherwise its intersections with $U_n$ and $\bigcup_{l\ne n}U_l$ would disconnect it. For any $d\in[x,x']\cap D$, nonexpansiveness on $D\cup U_n$ and $D\cup U_k$ gives
\[
  \norm{F(x)-F(x')}_\infty
    \le \norm{x-d}_1+\norm{d-x'}_1=\norm{x-x'}_1.
\]

For part~\textup{(\ref{item:collapse})}, we show that $F(A_{n+1})$ is dense in $Y$ for each $n\ge1$. Given $y\in Y$ and $N\ge1$, let $z$ agree with $y$ in its first $2N$ coordinates and set
\[
        z_{2r}=\frac{t_n}{4r},\qquad z_{2r-1}=\frac{1}{2r}\qquad(r>N).
\]
Then $z\in T_n$ and $\norm{z-y}_\infty\to0$ as $N\to\infty$, since $y\in c_0$. For $x\in U_n\setminus A_n$, Proposition~\ref{prop:extension} and \eqref{eq:code} give $|F(x)_{2r-1}|\le1/(4r)$ for all sufficiently large $r$. Hence $z\in T_n\setminus F(U_n\setminus A_n)=F(A_{n+1})$ by \eqref{eq:remainder}. If $O$ is a nonempty relatively open subset of $Y$, choose $x_n\in A_{n+1}$ with $F(x_n)\in O$ for each $n\ge1$. These points belong to $P$ and have disjoint supports, since $x_n$ is supported on $V_{n+1}$. Thus $\norm{x_n-x_m}_1=2$ for $n\ne m$.

Zero is also a limit of images of vectors with only two nonzero coordinates. Choose distinct vertices $s_m\in V_1$ and distinct vertices $v_m\in V_2$. The vectors $x_m=(e_{s_m}+e_{v_m})/2$ belong to $D$, since their restrictions to $V_1$ and $V_2$ each have norm $1/2$. They have norm one and disjoint supports, hence pairwise distance two. For each fixed $r$, $(x_m)_{\nu(r)}=0$ for all sufficiently large $m$. The uniform bound $1/(4r)$ in \eqref{eq:code} then gives $\norm{M_0(x_m)}_\infty\to0$. By \eqref{eq:compactbound}, $F(x_m)\to0=F(0)$.

For part~\textup{(\ref{item:face})}, the inclusions $b(D)\subseteq T_0$ and $A_1\subseteq P$ give
\[
        Y\setminus\bigcup_{n\ge0}T_n \ \subseteq\ R_1=F(A_1)\ \subseteq\ F(P).
\]
For $n\ge0$ and $N\ge1$, the closed subset of $Y$ on which $4r\,y_{2r}=t_n$ for every $r\ge N$ has empty interior. Indeed, changing $y_{2N}$ by an arbitrarily small amount within $[-1,1]$ gives a point outside this set. Thus each $T_n$ is a countable union of closed nowhere dense sets. By the Baire category theorem, the complement on the left is a dense $G_\delta$ in $Y$.
\end{proof}

\begin{proof}[Proof of Corollary~\ref{cor:self}]
Let $E_k=\ell_1$ for $k\le0$ and $E_k=c_0$ for $k\ge1$. We identify $Z$ isometrically with the $c_0$-sum of $(E_k)_{k\in\Z}$. Indeed, the nonpositive indices give $c_0(\N,\ell_1)$ after reindexing. For the positive indices, a family $(u_{k,j})_{k,j\ge1}$ belongs to $c_0(\N,c_0)$ precisely when, for each $\varepsilon>0$, only finitely many pairs $(k,j)$ satisfy $|u_{k,j}|\ge\varepsilon$. Thus any bijection between $\N\times\N$ and $\N$ gives a linear isometry from $c_0(\N,c_0)$ onto $c_0$.

In these coordinates, define $H$ on $B_Z$ by
\[
 (H(u))_k=\begin{cases}F(u_0),& k=1,\\ u_{k-1},&k\ne1.\end{cases}
\]
For $v\in B_Z$, the inverse has zeroth coordinate $F^{-1}(v_1)$ and $k$th coordinate $v_{k+1}$ for $k\ne0$. In both directions the coordinate norms still tend to zero as $|k|\to\infty$, since away from a single index the map is a shift. The supremum norm and the Lipschitz bound for $F$ give $\Lip(H)\le1$, and $H(0)=0$. For the explicit sequence $(x_m)$ at zero in the proof of Theorem~\ref{th:pair}, the vectors $z_m$ supported at $k=0$ with $(z_m)_0=x_m$ have pairwise distance two and satisfy $\norm{H(z_m)}_Z=\norm{F(x_m)}_\infty\to0$.

The functional $u\mapsto\sum_j(u_0)_j$ exposes the face $P_Z=\{u\in B_Z:u_0\in P\}$. The image of this face under $H$ is $\pi_1^{-1}(F(P))$, where $\pi_1(u)=u_1$. The projection $\pi_1:B_Z\to B_{c_0}$ is continuous, open and onto. Indeed, replacing $u_1$ by any $y\in B_{c_0}$ gives a point of $B_Z$ at distance $\norm{u_1-y}_\infty$ from $u$. By Theorem~\ref{th:pair}, $F(P)$ contains a dense $G_\delta$ subset $G$ of $B_{c_0}$. Hence $\pi_1^{-1}(G)$ is a dense $G_\delta$ subset of $B_Z$ contained in $H(P_Z)$.

Let $O$ be a nonempty relatively open subset of $B_Z$. Choose $v\in O$ and $\delta>0$ such that the relative ball of radius $\delta$ about $v$ lies in $O$. By part~\textup{(\ref{item:collapse})} of Theorem~\ref{th:pair}, there is a sequence $(x_m)$ in $P$ at pairwise distance two with $\norm{F(x_m)-v_1}_\infty<\delta$. Replacing the zeroth coordinate of $H^{-1}(v)$ by $x_m$ gives a point of $P_Z$ whose image lies in $O$. These points are at pairwise distance two in $Z$.
\end{proof}

\section*{Acknowledgements}
SS was funded by the UK Engineering and Physical Sciences Research Council (EPSRC) through a PhD Studentship. This work was supported by EPSRC grant EP/Z000580/1.

\subsection*{AI use declaration}
OpenAI Codex found the construction of the nonexpansive bijection from \(B_{\ell_1}\) onto \(B_{c_0}\) and developed its proof. We then wrote the paper after discussing the proof further with ChatGPT 6 to understand
the underlying mechanisms. We chose to present the argument starting with the midpoint obstruction in the reverse direction, followed by the role of Borel sets in obtaining surjectivity. After we wrote the paper ourselves, ChatGPT 6 was used for minor language editing of the penultimate draft in this stage only


\begin{thebibliography}{CKOW16}

\bibitem[CKOW16]{CKOW}
B.~Cascales, V.~Kadets, J.~Orihuela and E.~J.~Wingler,
\articledoi{10.1007/s13398-015-0261-3}{Plasticity of the unit ball of a strictly convex Banach space},
Rev. R. Acad. Cienc. Exactas F\'is. Nat. Ser. A Mat. RACSAM
\textbf{110} (2016), no.~2, 723--727.

\bibitem[Fak24]{Fakhoury}
M.~Fakhoury,
\articledoi{10.1016/j.jmaa.2023.127688}{Plasticity of the unit ball of some $C(K)$ spaces},
J. Math. Anal. Appl. \textbf{530} (2024), no.~2, 127688.

\bibitem[FH36]{FH}
H.~Freudenthal and W.~Hurewicz,
\articledoi{10.4064/fm-26-1-120-122}{Dehnungen, Verk\"urzungen, Isometrien},
Fund. Math. \textbf{26} (1936), 120--122.

\bibitem[Kec95]{Kechris}
A.~S.~Kechris,
\articledoi{10.1007/978-1-4612-4190-4}{Classical Descriptive Set Theory},
Graduate Texts in Mathematics \textbf{156} (Springer-Verlag, New York, 1995).

\bibitem[Kur25]{Kurik}
K.~A.~Kurik,
\articledoi{10.1016/j.jmaa.2024.128733}{Conditional plasticity of the unit ball of the $\ell_\infty$-sum of finitely many strictly convex Banach spaces},
J. Math. Anal. Appl. \textbf{541} (2025), no.~2, 128733.

\bibitem[Kur26]{Sphere}
K.~A.~Kurik,
\emph{Non-expansive maps between unit balls that send the sphere onto the sphere are linear isometries},
preprint (2026), \arxivref{2610.28111}.

\bibitem[KZ16]{KZellone}
V.~Kadets and O.~Zavarzina,
\articledoi{10.26565/2221-5646-2016-83-01}{Plasticity of the unit ball of $\ell_1$},
Visnyk of V.~N.~Karazin Kharkiv National University, Ser. Mathematics, Applied Mathematics and Mechanics
\textbf{83} (2016), 4--9.

\bibitem[KZ18]{KZ}
V.~Kadets and O.~Zavarzina,
\articledoi{10.1017/S0004972717001150}{Nonexpansive bijections to the unit ball of the $\ell_1$-sum of strictly convex Banach spaces},
Bull. Aust. Math. Soc. \textbf{97} (2018), no.~2, 285--292.

\bibitem[Leo22]{Leo}
N.~Leo,
\articledoi{10.1016/j.jmaa.2021.125718}{Plasticity of the unit ball of $c$ and $c_0$},
J. Math. Anal. Appl. \textbf{507} (2022), no.~1, 125718.

\bibitem[LR05]{LR}
G.~Lancien and B.~Randrianantoanina,
\articledoi{10.1007/BF02785360}{On the extension of H\"older maps with values in spaces of continuous functions},
Israel J. Math. \textbf{147} (2005), no.~1, 75--92.

\bibitem[McS34]{McShane}
E.~J.~McShane,
\articledoi{10.1090/S0002-9904-1934-05978-0}{Extension of range of functions},
Bull. Amer. Math. Soc. \textbf{40} (1934), no.~12, 837--842.

\bibitem[NPW06]{NPW}
S.~A.~Naimpally, Z.~Piotrowski and E.~J.~Wingler,
\articledoi{10.1016/j.jmaa.2005.04.070}{Plasticity in metric spaces},
J. Math. Anal. Appl. \textbf{313} (2006), no.~1, 38--48.

\bibitem[Tan26]{Tang}
J.~Tang, \emph{Plasticity of the closed unit ball of real $c_0$},
preprint (2026), \arxivref{2611.38716}.

\bibitem[Whi34]{Whitney}
H.~Whitney,
\articledoi{10.1090/S0002-9947-1934-1501735-3}{Analytic extensions of differentiable functions defined in closed sets},
Trans. Amer. Math. Soc. \textbf{36} (1934), no.~1, 63--89.

\bibitem[Zav18]{Zav}
O.~Zavarzina,
\articledoi{10.1215/20088752-2017-0050}{Nonexpansive bijections between unit balls of Banach spaces},
Ann. Funct. Anal. \textbf{9} (2018), no.~2, 271--281.

\end{thebibliography}
\end{document}